\pdfoutput=1
\documentclass[11pt,a4paper]{article}
\usepackage[T1]{fontenc}
\usepackage{lmodern}
\usepackage{amsmath,amssymb,amsthm,mathtools}
\usepackage[a4paper,margin=26mm,top=22mm,bottom=22mm]{geometry}
\usepackage{microtype}
\usepackage{booktabs}
\usepackage{xcolor}
\definecolor{inkblue}{HTML}{1F4464}
\usepackage[colorlinks=true,linkcolor=inkblue,citecolor=inkblue,urlcolor=inkblue,
 bookmarksnumbered=true,pdfencoding=auto,psdextra]{hyperref}
\hypersetup{pdftitle={Obstructions to local null controllability of the KdV equation at all critical lengths},
 pdfsubject={Boundary control of the Korteweg--de Vries equation at critical lengths},
 pdfauthor={Yuesheng Zhuo and Zhaobo Liu}}
\newtheorem{theorem}{Theorem}[section]
\newtheorem{lemma}[theorem]{Lemma}
\newtheorem{proposition}[theorem]{Proposition}
\newtheorem{corollary}[theorem]{Corollary}
\theoremstyle{remark}
\newtheorem{remark}[theorem]{Remark}
\numberwithin{equation}{section}
\allowdisplaybreaks[1]
\newcommand{\R}{\mathbb R}
\newcommand{\N}{\mathbb N}
\newcommand{\jump}[1]{\bigl[#1\bigr]_0^L}
\begin{document}
\begin{center}
{\Large\bfseries Obstructions to local null controllability\\[3pt]
of the KdV equation at all critical lengths\par}
\medskip
{\normalsize Yuesheng Zhuo \quad and \quad Zhaobo Liu\par}
\end{center}
\medskip

\begin{abstract}
We study the local null controllability of the Korteweg--de Vries equation
on \((0,L)\) with homogeneous Dirichlet boundary conditions and a single
right Neumann control in \(L^2(0,T)\), and prove two nonlinear obstructions
that settle the small-time question at every critical length \(L\). First,
when \(L=2\pi n\) (\(n\ge1\)), the difference between the \(n\)-th Dirichlet
eigenvalue of the KdV Lax operator and \(1/4\) satisfies a homogeneous
scalar equation along every distributional energy trajectory, so arbitrarily
small smooth states cannot be joined to zero in either direction in any
finite time, regardless of control size. Second, whenever the linearized
unreachable space has real dimension at least two, a zero-energy solution of
the same Lax operator yields a nondecreasing weighted moment and hence a
uniform terminal \(L^2\) lower bound for sufficiently short times and a
fixed small \(L^2(0,T)\) control ball. Combined with known positive results,
these obstructions classify small-time and finite-time local controllability
for all \(L>0\) and extend across the Sobolev endpoint scale for every
\(s\ge0\).
\end{abstract}



\section{Introduction}\label{sec:intro}

In this paper, we consider the boundary control system for the real
Korteweg--de Vries (KdV) equation, originally introduced in \cite{KdV1895}
as a model for long water waves in a shallow channel, posed on the interval
\(I=(0,L)\) with \(L>0\) and \(T>0\):
\begin{equation}\label{eq:pde}
\begin{cases}
 y_t+y_x+y_{xxx}+yy_x=0, & (t,x)\in(0,T)\times I,\\
 y(t,0)=y(t,L)=0,\qquad y_x(t,L)=u(t), &0<t<T,\\
 y(0,\cdot)=y_0. &
\end{cases}
\end{equation}
We work in the natural energy space
\(\mathcal E_T=C([0,T];L^2(I))\cap L^2(0,T;H_0^1(I))\), with
\(\|\cdot\|_2=\|\cdot\|_{L^2(I)}\) and \(y(t)=y(t,\cdot)\). For \(u\in L^2(0,T)\), the boundary condition is understood in the weak sense of
\cite[Definition~3.1]{NgDir}.

\subsection{Background and open problems}

The controllability of the KdV equation on bounded domains was first studied by
Russell and Zhang \cite{RussellZhang} and Rosier \cite{Rosier} (see also the
tutorial \cite{Cerpa2014} for other boundary and internal control
configurations).
For \eqref{eq:pde}, Rosier \cite{Rosier} proved that the linearized system
is exactly controllable in every positive time if and only if \(L\) lies
outside the set of critical lengths
\begin{equation}\label{eq:critical-set}
 \mathcal N=\left\{2\pi\sqrt{\frac{k^2+k\ell+\ell^2}{3}}:
                 k,\ell\in\N^*\right\},\qquad \N^*=\{1,2,\ldots\},
\end{equation}
and deduced small-time local exact controllability of \eqref{eq:pde} with
\(L^2(I)\) states and \(L^2(0,T)\) controls at every \(L\notin\mathcal N\).
When \(L\in\mathcal N\), the reachable space from zero of the linearized
system has a nonzero finite-dimensional orthogonal complement
\(\mathcal M_L\) in \(L^2(I)\), which is independent of \(T>0\).

For critical lengths, Cerpa \cite{Cerpa} proved large-time local exact
controllability when \(\dim_{\R}\mathcal M_L=2\), and Cerpa and Cr\'epeau
\cite[Theorem~1.9, Remark~1.10, and Section~3]{CC09} extended large-time
controllability to every critical length
\(L\in\mathcal N\setminus 2\pi\N^*\) by combining quadratic reachability
with the fixed-point argument of \cite{Cerpa}. For
\(L=2\pi n\), where \(\mathcal M_L\) contains the static mode \(1-\cos x\),
Coron and Cr\'epeau \cite[Theorem~2]{CoronCrepeau} (see also
\cite[Section~8.2]{CoronBook}) stated small-time local exact controllability
when \(\dim_{\R}\mathcal M_L=1\) via a cubic power-series expansion, and that
cubic step was used in \cite[Sections~4 and~5]{CC09} to treat general
\(L=2\pi n\) in large time. Coron formulated the general small-time controllability problem
at critical lengths in \cite[Open Problem~10]{Coron2007}.

Small-time obstructions at critical lengths with \(\dim_{\R}\mathcal M_L\ge2\) were subsequently
established under positive-order Sobolev smallness on the control. More
precisely, Coron, Koenig, and Nguyen \cite[Theorems~1.2 and~5.1]{CKN}
proved small-time local non-controllability for critical lengths
\(L\in\mathcal N\) represented in \eqref{eq:critical-set} by \((k,\ell)\)
satisfying \(2k+\ell\not\equiv0\pmod3\), a condition depending only on \(L\)
as recalled in Section~\ref{sec:spectrum}, with \(H^1\) or zero-extended
\(H^{2/3}\) controls. Nguyen \cite[Theorem~1.1]{Nguyen} later lowered the
required control regularity to \(H^{1/2}\) in the energy class. For the remaining critical
lengths represented by \(k>\ell\) with \(2k+\ell\equiv0\pmod3\), Niu and
Xiang \cite[Main Theorem]{NX} proved an obstruction with \(H^{4/3}\)
controls, later lowered to \(H^{7/6}\) by Nguyen
\cite[Theorem~1.2]{Nguyen}. As shown for other nonlinear PDEs by
Marbach \cite{Marbach2018} and Beauchard and Marbach
\cite{BM2018,BM2020}, small-time local controllability can depend sensitively
on the Sobolev regularity of the control. In
\cite[Open Problems~1.3 and~1.6]{CKN}, Coron, Koenig, and Nguyen asked
whether the KdV obstruction persists for \(L^2(0,T)\) controls, what the
smallest exponent \(s\) is in the endpoint scale \((D(A^s),H^s(0,T))\) with
\(A\) defined in \eqref{eq:operator} below, and whether the obstruction
holds whenever \(\dim_{\R}\mathcal M_L>1\).

\subsection{Main results}

Our first main result deals with critical lengths of the form
\(L=2\pi n\), where \(\mathcal M_L\) contains the static mode \(1-\cos x\).
It shows that local controllability to or from zero fails in every finite
time, with no smallness assumption on the control.

\begin{theorem}\label{thm:static}
Let \(L=2\pi n\), \(n\in\N^*\), and let \(\psi\in C_c^\infty(I)\) be
nonzero and nonnegative. For every \(\rho>0\) and every \(T>0\), no real
trajectory \(y\in\mathcal E_T\) solving
\(y_t+y_x+y_{xxx}+yy_x=0\) in the sense of distributions on \((0,T)\times I\)
joins \(\rho\psi\) and \(0\) in either direction. Moreover, there exist
constants \(c_{L,\psi}>0\), depending only on \(L\) and \(\psi\), and
\(K_L>0\), depending only on \(L\), such that for every \(\rho>0\), every
\(T>0\), and every such trajectory \(y\in\mathcal E_T\) with \(y(0)=\rho\psi\) and
\(M=\sup_{0\le t\le T}\|y(t)\|_2\le1\),
\begin{equation}\label{eq:static-bound}
 \|y(T)\|_2\ge c_{L,\psi}\rho e^{-K_L M T}.
\end{equation}
\end{theorem}

Our second main result establishes a uniform small-time, small-control
obstruction in \(L^2(0,T)\) whenever the linearized unreachable space has real
dimension at least two.

\begin{theorem}\label{thm:rotating}
For every \(L\in\mathcal N\) with \(\dim_{\R}\mathcal M_L\ge2\), there exist
\(T_0,\eta,\rho_0,c>0\) and a nonzero real \(\psi\in C_c^\infty(I)\) such
that, for every \(0<T\le T_0\), every \(0<\rho<\rho_0\), and every real
\(u\in L^2(0,T)\) with \(\|u\|_{L^2(0,T)}<\eta\), the energy solution of
\eqref{eq:pde} from \(y_0=\rho\psi\) satisfies
\begin{equation}\label{eq:terminal-bound}
 \|y(T)\|_2\ge c\rho.
\end{equation}
\end{theorem}

To state the resulting classification precisely, fix \(T>0\) in the energy
class \(\mathcal E_T\). We say that \eqref{eq:pde} has \emph{small-control
local exact} (resp.\ \emph{null}) \emph{controllability} at time \(T\) if for
every \(\eta>0\) there exists \(\delta>0\) such that every
\((y_0,y_T)\in L^2(I)^2\) with \(\|y_0\|_2+\|y_T\|_2<\delta\) (resp.\ with
\(y_T=0\)) is joined by an energy solution of \eqref{eq:pde} with
\(\|u\|_{L^2(0,T)}<\eta\). Similarly, \eqref{eq:pde} has \emph{unrestricted
local null controllability} (resp.\ \emph{unrestricted local reachability
from zero}) at time \(T\) if there exists \(\delta>0\) such that every
\(y_0\in L^2(I)\) with \(\|y_0\|_2<\delta\) can be steered to \(0\) (resp.\
every \(y_T\in L^2(I)\) with \(\|y_T\|_2<\delta\) can be reached from \(0\))
by an energy solution with some \(u\in L^2(0,T)\).

Combining Theorems~\ref{thm:static} and~\ref{thm:rotating} with the
positive controllability results of \cite{Cerpa,CC09,Rosier}, we obtain the
following classification across all lengths \(L>0\).

\begin{corollary}\label{cor:classification}
Consider \eqref{eq:pde} in the energy framework with states in \(L^2(I)\)
and controls in \(L^2(0,T)\).
\begin{enumerate}
\item[(i)] Small-control local null controllability (equivalently,
small-control local exact controllability) holds for every \(T>0\) if and
only if \(L\notin\mathcal N\).
\item[(ii)] If \(L\in 2\pi\N^*\), then both unrestricted local null
controllability and unrestricted local reachability from zero fail at every
finite time \(T>0\). In particular, unrestricted local exact controllability
fails.
\item[(iii)] If \(L\in\mathcal N\setminus 2\pi\N^*\), then there exist
\(T_0(L)>0\) and \(T_1(L)>0\) such that small-control local null
controllability fails for all \(0<T\le T_0(L)\), whereas small-control local
exact controllability holds for all \(T>T_1(L)\).
\end{enumerate}
\end{corollary}

\begin{proof}
For (i), if \(L\notin\mathcal N\), then Rosier's fixed-point construction
\cite[Theorem~1.3]{Rosier} gives local exact controllability at every
\(T>0\) with \(\|u\|_{L^2(0,T)}\to0\) as \(\|y_0\|_2+\|y_T\|_2\to0\), hence
small-control local exact and null controllability at every \(T>0\).
For \(L\in2\pi\N^*\), Theorem~\ref{thm:static} gives (ii).
Every other critical length satisfies \(\dim_{\R}\mathcal M_L\ge2\) by
Proposition~\ref{prop:dimension}, so Theorem~\ref{thm:rotating} gives the
small-time obstruction. This proves (i) and the small-time part of (iii).
At these latter lengths there is no static mode. As noted at the start of
\cite[Section~5]{CC09}, combining the quadratic power-series reachability of
\cite[Section~3]{CC09} with the fixed-point argument of \cite{Cerpa} does not
use \cite[Section~4]{CC09} or \cite{CoronCrepeau}. For all \(T>T_1(L)\), this
produces energy solutions in \(\mathcal E_T\) with controls satisfying
\(\|u\|_{L^2(0,T)}\le C(L,T)(\|y_0\|_2+\|y_T\|_2)^{1/2}\) for some
\(C(L,T)>0\) by \cite[Theorem~1.9 and Remark~1.10]{CC09}. This establishes
the large-time part of (iii).
\end{proof}

We also address the scale of smoother state and control spaces from
\cite[Open Problem~1.3]{CKN}. Let us set
\(\mathcal L=\partial_x+\partial_x^3\) and define on complex \(L^2(I)\) the
unbounded operator
\begin{equation}\label{eq:operator}
 Av=\mathcal Lv,\qquad D(A)=\{v\in H^3(I):v(0)=v(L)=v'(L)=0\}.
\end{equation}
By \cite[Proposition~3.1]{Rosier}, \(-A\) generates a contraction semigroup,
so \(A\) is maximal accretive, with \(\ker A=\mathbb C(1-\cos x)\) when
\(L=2\pi n\) and \(\ker A=\{0\}\) otherwise. We consider its nonnegative
sectorial powers (\(A^0=\mathrm{Id}\)) with graph norms on real states.
Recall from \cite[Section~3.1]{Haase} that the shifted resolvent
construction \((\mu+A)^{-1}\) for \(\mu>0\) and the inclusion
\(D(A^m)\subset D(A^s)\) for every \(s\ge0\) and every integer \(m\ge s\)
remain valid when \(A\) is not injective.

\begin{corollary}\label{cor:powers}
For every \(L\in\mathcal N\) and every \(s\ge0\), small-control local null
and exact controllability fail in sufficiently small time in the energy
framework with endpoint states in \(D(A^s)\) and controls in \(H^s(0,T)\).
When \(L\in 2\pi\N^*\), both unrestricted local null controllability and
unrestricted local reachability from zero fail at every finite time \(T>0\).
\end{corollary}

\begin{proof}
Every iterate of \(\mathcal L\) preserves \(C_c^\infty(I)\), so \(\psi\)
from Theorem~\ref{thm:static} or~\ref{thm:rotating} lies in every \(D(A^s)\)
and \(\rho\psi\to0\) in its graph norm as \(\rho\to0\). We equip \(H^s(0,T)\) with the standard restriction norm from \(H^s(\R)\),
defined via the unitary Fourier transform and the weight
\((1+|\xi|^2)^{s/2}\). Then \(\|u\|_{L^2(0,T)}\le\|u\|_{H^s(0,T)}\)
uniformly in \(T\). Hence
Theorems~\ref{thm:static} and~\ref{thm:rotating} exclude all these transfers.
\end{proof}

\begin{remark}\label{rem:scope}
The obstructions above apply to every stronger solution class inside
\(\mathcal E_T\). At \(L=2\pi n\), Theorem~\ref{thm:static} conflicts with
\cite[Theorem~2]{CoronCrepeau} and \cite[Sections~4 and~5]{CC09}, which
assert local exact controllability in the same energy class \(\mathcal E_T\).
In Section~\ref{sec:cc-check}, we verify directly that the cubic coefficient
in \cite[(2.28)]{CoronCrepeau} and the endpoint difference in
\cite[Lemma~11]{CoronCrepeau} vanish identically.
\end{remark}

\subsection{Ideas of the proof}

Both theorems rely on the KdV Lax operator \(-\partial_x^2-a\) with
\(a=y/6\) \cite{Lax}. For Theorem~\ref{thm:static}
(Section~\ref{sec:static}), we track the increasing Dirichlet eigenvalues
\(\lambda_j(a)\) of \(-\partial_x^2-a\) and their normalized eigenfunctions
\(\varphi_j(a)\). Since both \(\varphi_j^2\) and \((\varphi_j^2)_x\) vanish
at both endpoints, testing the equation against \(\varphi_j^2\) avoids any
boundary traces of \(a_x\). A forward time average justifies this computation
at energy regularity and yields
\[
 \frac{d}{dt}\lambda_j(a(t))
 =(4\lambda_j(a(t))-1)\int_I a(t,x)\bigl(\varphi_j(a(t))^2\bigr)_x\,dx.
\]
Hence the threshold \(\lambda_j=1/4\) is preserved along every finite
distributional energy trajectory. At \(L=2\pi n\), the \(n\)-th Dirichlet
eigenvalue of \(-\partial_x^2\) equals \(1/4\), whereas any nonzero nonnegative
potential lowers \(\lambda_n\) by the min--max principle.

For Theorem~\ref{thm:rotating}
(Sections~\ref{sec:lift}--\ref{sec:rotating}), we instead construct a backward
solution \(f\) of the Lax equations at spectral parameter zero with
\((f,f_x)(T,0)=(1,0)\). A direct \(L^2\) energy estimate for \(f-1\) uses only
the \(C([0,T];L^2(I))\) bound on \(y\) and keeps \(f\) close to \(1\) in
\(H^2(I)\). We then combine the conservation laws for \(f^{\pm2}\) with a
weight built from a rotating uncontrollable mode and a spatial primitive of
\(f^{-2}-1\). A single correction cancels the leading interior flux, while a
weighted \(L^2\) term for the primitive supplies the missing positive boundary
contribution. This yields a nondecreasing functional \(J(t)\) on \([0,T]\) for
\(T\le T_0(L)\). Choosing the mode phase so that the weight has nonnegative
spatial integral, we use an elementary Taylor comparison to bound \(J(0)\) from
below by a positive multiple of \(\rho\) for \(y_0=\rho\psi\) with small
\(\rho>0\). Since the terminal condition bounds \(J(T)\) by a multiple of
\(\|y(T)\|_2\), monotonicity yields \eqref{eq:terminal-bound}.

\paragraph*{Notation.}
Throughout the proofs, we write \(\|\cdot\|_p=\|\cdot\|_{L^p(I)}\) for
\(p\in\{1,2,\infty\}\),
\(\|v\|_{H^2(I)}^2=\sum_{m=0}^2\|\partial_x^m v\|_2^2\), and
\([w]_0^L=w(L)-w(0)\). We denote by \(C_L>0\) a generic constant depending
only on \(L\), which may change from line to line, and write \(O_L(X)\) for a
quantity bounded in absolute value by \(C_L|X|\).

\section{Critical lengths, arithmetic decomposition, and spectral modes}
\label{sec:spectrum}

Let us write \(L_Q=2\pi\sqrt{Q/3}\) for each positive integer \(Q\)
represented as \(Q=k^2+k\ell+\ell^2\) with \(k,\ell\in\N^*\). Recall from
Rosier's characterization \cite[Section~3]{Rosier} and the decomposition of
Cerpa and Cr\'epeau \cite[(7)--(12) and Lemma~1.3]{CC09} that, at \(L=L_Q\),
the unreachable subspace \(\mathcal M_L\) decomposes into one rotating real
plane per pair \((k,\ell)\) with \(k>\ell\) and one static line
\(\R(1-\cos x)\) when \(k=\ell\). Each complex mode satisfies
\begin{equation}\label{eq:critical-bvp}
 \mathcal L\phi=ip\phi,\qquad \phi(0)=\phi(L)=\phi'(0)=\phi'(L)=0,
\end{equation}
where \(p=(2k+\ell)(k-\ell)(k+2\ell)/(3Q)^{3/2}\). The characteristic roots
of \(\mathcal L-ip\) are \(-\frac{2\pi i}{3L}(2k+\ell)\),
\(\frac{2\pi i}{3L}(k-\ell)\), and \(\frac{2\pi i}{3L}(k+2\ell)\).
Their pairwise differences lie in \(\frac{2\pi i}{L}\mathbb Z\), so all three
exponentials share the value \(e^{2i\theta}=\exp(-2\pi i(2k+\ell)/3)\) at
\(x=L\), with \(\theta\in\{0,\pi/3,2\pi/3\}\). Since
\(2k+\ell\equiv\ell-k\pmod3\) and \(Q\equiv(k-\ell)^2\pmod3\), this phase
equals \(1\) if and only if \(3\mid Q\). By ODE uniqueness for
\eqref{eq:critical-bvp}, \(\phi''(0)\ne0\). Normalizing
\(\phi''(0)=e^{-i\theta}\) gives \(\phi''(L)=e^{i\theta}\), and integrating
\eqref{eq:critical-bvp} over \(I\) yields
\begin{equation}\label{eq:mode-endpoints}
 \phi''(0)=e^{-i\theta},\qquad \phi''(L)=e^{i\theta},\qquad
 p\int_I\phi\,dx=2\sin\theta.
\end{equation}
For fixed \(L\), distinct pairs \(k>\ell\) give distinct frequencies \(p>0\),
whereas \(k=\ell=n\) gives \(L=2\pi n\), \(p=0\), and the static mode
\(1-\cos x\).

\begin{proposition}\label{prop:dimension}
At each critical length \(L=L_Q\),
\begin{equation}\label{eq:dimension}
 \dim_{\R}\mathcal M_L
 =\#\{(k,\ell)\in(\N^*)^2:k^2+k\ell+\ell^2=Q\}
 =\sum_{m\mid Q}\chi_3(m)-\mathbf 1_{\{\sqrt Q\in\N^*\}},
\end{equation}
where \(\chi_3(m)=0,1,-1\) according as \(m\equiv0,1,2\pmod3\). In particular,
\(\dim_{\R}\mathcal M_L\ge2\) if and only if \(Q\) admits a representation with
\(k>\ell\) (equivalently, \(L\) admits a rotating mode), and every
\(L\in\mathcal N\setminus 2\pi\N^*\) satisfies \(\dim_{\R}\mathcal M_L\ge2\).
\end{proposition}

\begin{proof}
Interchanging \(k\) and \(\ell\) counts each rotating plane twice and a static
line once, which gives the first equality and the criterion since \(k=\ell=n\)
gives \(L=2\pi n\). By Hirschhorn's formula \cite[(3)]{Hirschhorn}, the number of
integer solutions to \(k^2+k\ell+\ell^2=Q\) is \(6\sum_{m\mid Q}\chi_3(m)\).
Because \(|k+\ell e^{i\pi/3}|^2=k^2+k\ell+\ell^2\), multiplication by
\(e^{i\pi/3}\) partitions them into orbits of size \(6\). Each orbit meets the
open sector \(k,\ell>0\) once, except for the single orbit on the bounding rays
when \(Q\) is a square.
\end{proof}

For five representative critical lengths with \(3\mid Q\) (unit phase), the
table below lists all pairs \(k\ge\ell\ge1\) with \(k^2+k\ell+\ell^2=Q\),
together with the frequency numerators \((2k+\ell)(k-\ell)(k+2\ell)\).
\begin{center}
\begin{tabular}{@{}rclc@{}}
\toprule
\(Q\) & Pairs \(k\ge\ell\ge1\) & Frequency numerators
    & \(\dim_{\R}\mathcal M_{L_Q}\)\\
\midrule
\(21\) & \((4,1)\) & \(162\) & \(2\)\\
\(39\) & \((5,2)\) & \(324\) & \(2\)\\
\(63\) & \((6,3)\) & \(540\) & \(2\)\\
\(147\) & \((11,2),(7,7)\) & \(3240,\ 0\) & \(3\)\\
\(273\) & \((16,1),(11,8)\) & \(8910,\ 2430\) & \(4\)\\
\bottomrule
\end{tabular}
\end{center}
For \(Q=3\cdot7^{d-1}\) (\(d\ge2\)), \(Q\) is not a square and
\eqref{eq:dimension} gives \(\dim_{\R}\mathcal M_{L_Q}=d\), so every
dimension \(d\ge2\) occurs at a critical length of unit phase. Moreover, for
\(Q=3n^2\), \eqref{eq:dimension} yields
\[
 \dim_{\R}\mathcal M_{2\pi n}
 =\prod_{\substack{r\mid n\text{ prime}\\ r\equiv1\,(\mathrm{mod}\,3)}}\bigl(2v_r(n)+1\bigr),
\]
with the empty product equal to \(1\), where \(v_r(n)\) denotes the \(r\)-adic
valuation of \(n\). Thus \(L=2\pi n\)
admits a rotating mode if and only if \(n\) has a prime factor
\(r\equiv1\pmod3\), the smallest example being \(L=14\pi\).

\section{A Dirichlet spectral obstruction at \texorpdfstring{$L\in 2\pi\N^*$}{L = 2 pi n}}
\label{sec:static}

\subsection{Proof of Theorem~\ref{thm:static}}

For any \(L>0\) and \(T>0\), consider real distributional solutions of
\begin{equation}\label{eq:a-pde}
 a_t+a_x+a_{xxx}+6aa_x=0,\qquad a\in\mathcal E_T.
\end{equation}
For every mild or weak energy solution \(y\) of \eqref{eq:pde} in the sense
of \cite[Section~3]{CoronCrepeau} or \cite[Definition~3.1]{NgDir}, the
rescaled state \(a=y/6\) satisfies \eqref{eq:a-pde} in the sense of
distributions on \((0,T)\times I\).

For real \(a\in L^2(I)\), let \(\lambda_1(a)<\lambda_2(a)<\cdots\) be the
Dirichlet eigenvalues of \(-\partial_x^2-a\) on \(I\), and let \(\varphi_j(a)\)
be the real unit-\(L^2\) eigenfunction with \(\varphi_j(a)'(0)>0\).

\begin{lemma}\label{lem:balance}
Let \(a\in\mathcal E_T\) be a real distributional solution of
\(a_t+a_x+a_{xxx}+6aa_x=\partial_xG\) on
\((0,T)\times I\), with real \(G\in C([0,T];L^1(I))\). Then for every
\(j\ge1\), \(\lambda=\lambda_j(a(t))\) lies in \(C^1([0,T])\), and with
\(\varphi=\varphi_j(a(t))\) we have
\begin{equation}\label{eq:fixed-balance}
 \frac{d\lambda}{dt}
 =(4\lambda-1)\int_I a(\varphi^2)_x\,dx+\int_I G(\varphi^2)_x\,dx
 \qquad\text{on }[0,T].
\end{equation}
\end{lemma}

\begin{proof}
Fix \(j\ge1\) and let \(a\) range over a bounded subset of real \(L^2(I)\). For
real \(v\in H_0^1(I)\) with \(\|v\|_2=1\),
\[
 \left|\int_I av^2\,dx\right|
 \le\|a\|_1\|v\|_\infty^2
 \le 2\sqrt L\,\|a\|_2\|v'\|_2
 \le\tfrac12\|v'\|_2^2+2L\|a\|_2^2.
\]
By min--max comparison with \(-\partial_x^2\), \(\lambda_j(a)\) is uniformly
bounded, as are \(\|v'\|_2\) and \(\|v^2\|_2\le\|v\|_\infty\) on the
\(L^2\)-unit sphere \(S_j(a)\) in the span of \(\varphi_1(a),\dots,\varphi_j(a)\).
Testing the min--max formula for \(\lambda_j(\tilde a)\) on \(S_j(a)\) and
interchanging \(a\) and \(\tilde a\) gives a uniform Lipschitz bound for
\(\lambda_j\). Then \(\varphi_j''=-(a+\lambda_j)\varphi_j\) bounds
\(\varphi_j(a)\) uniformly in \(H^2(I)\). Compactness of
\(H^2(I)\hookrightarrow C^1(\overline I)\), simplicity, and ODE uniqueness
ensure that \(a\mapsto\varphi_j(a)\) is continuous from \(L^2(I)\) to
\(C^1(\overline I)\).

Assume first that \(a\in C^1([0,T];L^2(I))\cap C([0,T];H_0^1(I))\). Testing the
eigenvalue equations for \(a(t)\) and \(a(s)\) against \(\varphi(s)\) and
\(\varphi(t)\), subtracting, and taking the difference quotient as \(s\to t\)
gives \(\lambda'(t)=-\int_I a_t(t)w(t)\,dx\), where \(w=\varphi^2\), since
\(\int_I\varphi(s)\varphi(t)\,dx\to1\). For each \(t\in[0,T]\),
\(a(t)\in H_0^1(I)\) implies that both \(\varphi(t)\) and \(w(t)\) lie in
\(H^3(I)\), with \(w=w_x=0\) at both endpoints. Because
\(a_t,a_x\in C([0,T];L^2(I))\) and \(G-a-3a^2\in C([0,T];L^1(I))\), the
distributional equation yields, for all \(t\in[0,T]\) and
\(\zeta\in C_c^\infty(I)\),
\[
 -\int_I a_t(t)\zeta\,dx
 =\int_I\bigl((G-a-3a^2)\zeta'+a_x\zeta''\bigr)\,dx.
\]
Since \(w(t)\in H^2(I)\) satisfies \(w=w_x=0\) at both endpoints, it is a limit
in \(H^2(I)\), and hence in \(C^1(\overline I)\), of functions in
\(C_c^\infty(I)\), so this identity holds for \(\zeta=w(t)\). Integrating
\(a_x w_{xx}\) by parts using \(a(t,0)=a(t,L)=0\) and substituting
\(w_{xxx}=-4(a+\lambda)w_x-2a_xw\) gives
\[
 \lambda'(t)
 =\int_I\bigl((G-a-3a^2)w_x-aw_{xxx}\bigr)\,dx
 =\int_I\bigl((G+(4\lambda-1)a)w_x+(a^2w)_x\bigr)\,dx.
\]
The last term integrates to zero, which proves \eqref{eq:fixed-balance} for
smooth-in-time \(a\).

For general \(a\in\mathcal E_T\) and \(0<\delta<T\), set
\(\bar v(t)=\delta^{-1}\int_t^{t+\delta}v(r)\,dr\) on \([0,T-\delta]\). Then
\(\bar a\in C^1([0,T-\delta];L^2(I))\cap C([0,T-\delta];H_0^1(I))\) solves the
same equation on \((0,T-\delta)\times I\) with \(G\) replaced by
\(\tilde G=\bar G+3((\bar a)^2-\overline{a^2})\in C([0,T-\delta];L^1(I))\).
For any \(t\in(0,T)\), as \(\delta\downarrow0\) we have \(\bar a\to a\) in
\(C([0,t];L^2(I))\) and \(\tilde G\to G\) in \(C([0,t];L^1(I))\). Passing to
the limit in the integrated form of \eqref{eq:fixed-balance} on \([0,t]\) by
the continuity proved above, and using continuity up to \(t=T\), yields
\(\lambda\in C^1([0,T])\) and \eqref{eq:fixed-balance} on \([0,T]\).
\end{proof}

\begin{proof}[Proof of Theorem~\ref{thm:static}]
For \(L=2\pi n\), the \(n\)-th Dirichlet eigenvalue of \(-\partial_x^2\) is
\(\lambda_n(0)=(n\pi/L)^2=1/4\). On the \(L^2\)-unit sphere \(S_n(0)\) in the
span of \(\sin(k\pi x/L)\) (\(1\le k\le n\)), compactness gives a positive
minimum \(c_0>0\) for \(v\mapsto\frac16\int_I\psi v^2\,dx\), since no element
of \(S_n(0)\) vanishes on an interval. By the min--max principle,
\(\lambda_n(\rho\psi/6)\le1/4-c_0\rho\) for all \(\rho>0\).

For any real distributional solution \(y\in\mathcal E_T\) of \eqref{eq:pde},
set \(a=y/6\) and \(\varphi_n=\varphi_n(a(t))\). Integrating
\eqref{eq:fixed-balance} with \(G=0\) over \([0,T]\) yields
\[
 \lambda_n(a(T))-\tfrac14
 =\bigl(\lambda_n(a(0))-\tfrac14\bigr)
 \exp\!\left(4\int_0^T\!\int_I a(t,x)\bigl(\varphi_n^2\bigr)_x\,dx\,dt\right).
\]
Since the exponential is strictly positive, \(\lambda_n(a(T))=1/4\) if and only
if \(\lambda_n(a(0))=1/4\). As \(\lambda_n(0)=1/4\) and
\(\lambda_n(\rho\psi/6)<1/4\), neither transfer is possible.

If \(y(0)=\rho\psi\) and \(M=\sup_{0\le t\le T}\|y(t)\|_2\le1\), the uniform
\(H^2\) and Lipschitz bounds in Lemma~\ref{lem:balance} provide a constant
\(C_0>0\) depending only on \(L\) such that
\(\bigl|\int_I a(t,x)(\varphi_n^2)_x\,dx\bigr|\le C_0 M\) for all
\(t\in[0,T]\) and \(\bigl|\lambda_n(a(T))-1/4\bigr|\le C_0\|y(T)\|_2\).
Combining these bounds with the exponential identity yields
\[
 C_0\|y(T)\|_2\ge\tfrac14-\lambda_n(a(T))\ge c_0\rho e^{-4C_0 M T},
\]
which gives \eqref{eq:static-bound} with \(c_{L,\psi}=c_0/C_0\) and
\(K_L=4C_0\).
\end{proof}

\subsection{Comparison with the cubic power-series expansion}
\label{sec:cc-check}

We now compare Theorem~\ref{thm:static} directly with the cubic power-series
expansion of \cite{CoronCrepeau} at \(L=2\pi n\).

First, let \((\alpha,\beta)\) satisfy \cite[(2.19)--(2.27)]{CoronCrepeau} with
zero initial and terminal states, and for \(\sigma\in\R\setminus\{0\}\) set
\(a_\sigma=(\sigma\alpha+\sigma^2\beta)/6\in\mathcal E_T\). Then \(a_\sigma\)
solves \eqref{eq:a-pde} with forcing \(\partial_x G\), where
\(G=\sigma^3\alpha\beta/6+\sigma^4\beta^2/12\in C([0,T];L^1(I))\), and
\(\lambda_n(a_\sigma)-1/4\) vanishes at \(t=0\) and \(t=T\). Multiplying
\eqref{eq:fixed-balance} by the integrating factor normalized at \(t=0\),
integrating over \([0,T]\), and dividing by \(\sigma^3\), we let
\(\sigma\to0\). Since \(a_\sigma\to0\) in \(C([0,T];L^2(I))\), the integrating
factor tends uniformly to \(1\), \((\varphi_n(a_\sigma)^2)_x\to L^{-1}\sin x\)
uniformly, and \(G/\sigma^3\to\alpha\beta/6\) in \(C([0,T];L^1(I))\). Passing
to the limit yields
\[
 \int_0^T\!\int_I\alpha\beta\sin x\,dx\,dt=0,
\]
whereas \cite[(2.28)]{CoronCrepeau} requires this integral to be nonzero.

Second, we check \cite[Lemma~11, p.~377]{CoronCrepeau} directly in the
notation of \cite{CoronCrepeau}. Set \(w_0=1-\cos x\), so that
\(\mathcal Lw_0=0\) and \(w_0=w_0'=0\) at both endpoints, and denote the
Wronskian by \(W(v,w)=vw'-v'w\). For any admissible spectral parameter
\(\lambda=2i\alpha_0(4\alpha_0^2-1)\ne0\) in \cite[Lemma~11]{CoronCrepeau},
with \(\alpha_0\in{\R\setminus[-1/\sqrt3,1/\sqrt3]}\) denoted by \(a\) in
\cite{CoronCrepeau}, let \(y_\lambda\) and \(z_\lambda\) solve
\cite[(2.47)--(2.48), (2.61)--(2.62)]{CoronCrepeau}, namely
\((\mathcal L+\lambda)y_\lambda=0\) and
\((\mathcal L+2\lambda)z_\lambda=-y_\lambda y_\lambda'\) with homogeneous
Dirichlet boundary conditions. Define
\[
 3\lambda U=W(w_0,y_\lambda),\qquad
 6\lambda V=W(w_0,z_\lambda)+W(U,y_\lambda).
\]
Since \(w_0=w_0'=0\) and \(y_\lambda=z_\lambda=0\) at both endpoints, both
\(U\) and \(V\) and their first derivatives vanish at \(x=0\) and \(x=L\). The
Wronskian identity
\[
 \mathcal LW(v,w)
 =W(\mathcal Lv,w)+W(v,\mathcal Lw)+3\bigl(v'\mathcal Lw-(\mathcal Lv)w'\bigr)
\]
gives \((\mathcal L+\lambda)U=-w_0'y_\lambda\). Applying the same identity to
\(V\) and using
\(W(w_0,y_\lambda y_\lambda')+W(y_\lambda w_0',y_\lambda)
=(y_\lambda W(w_0,y_\lambda))'\), we obtain
\[
 6\lambda\bigl((\mathcal L+2\lambda)V+w_0'z_\lambda+y_\lambda U'\bigr)
 =\bigl(y_\lambda(3\lambda U-W(w_0,y_\lambda))\bigr)'=0.
\]
By uniqueness in
\cite[(2.53)--(2.54), (2.64)--(2.65), (2.72)--(2.73)]{CoronCrepeau}, the
functions \(\phi_\lambda,\delta_\lambda,\psi_\lambda\) defined there satisfy
\(U=-\phi_\lambda\) and \(V=\delta_\lambda-\psi_\lambda\). Thus the endpoint
difference in \cite[Lemma~11]{CoronCrepeau} is
\(\delta_\lambda'(L)-\psi_\lambda'(L)=V'(L)=0\) for every admissible parameter.

\begin{remark}\label{rem:appendixC}
In the proof of \cite[Lemma~11]{CoronCrepeau} (Appendix~C, pp.~394--395),
two errors affect the boundary calculation. With
\(b_0\in{\R\setminus[-1/\sqrt3,1/\sqrt3]}\) (denoted by \(b\) in
\cite{CoronCrepeau}) satisfying \(-2\lambda=2ib_0(4b_0^2-1)\), let \(k_1\) be
the particular solution in (C.4)--(C.5) and let \(y_{-2\lambda}\) solve
\((\mathcal L-2\lambda)y_{-2\lambda}=0\). In (C.3), the term \(k_1(0)\) in
\(k_1(L)-k_1(0)\) omits the factor \(e^{(-\sqrt{3b_0^2-1}+ib_0)L}\), so the
right Dirichlet condition fails. In (C.6), the factor identified as
\(\overline{y_{-2\lambda}}\) retains the unconjugated term \(-e^{2ib_0x}\).
\end{remark}

\section{Smooth approximation and the backward Lax lift}\label{sec:lift}

For \(y_0=\rho\psi\) with \(\psi\in C_c^\infty(I)\), controls in
\(C_c^\infty(0,T)\) satisfy all corner compatibility conditions, so the
corresponding classical solutions \cite[Theorem~4.1]{BSZ} coincide with the
energy solutions \cite[Remark~3.3 and Proposition~3.4]{NgDir}. For
\(0<T\le1\), extending \(u\in L^2(0,T)\) by zero to \((0,1)\) preserves its
\(L^2\) norm. By the linear and bilinear estimates in
\cite[Propositions~3.1 and~3.4, and Remark~3.2]{NgDir}, the solution map is
Lipschitz from a small ball in \(L^2(I)\times L^2(0,1)\) into \(\mathcal E_1\),
with radius independent of \(T\). Since \(C_c^\infty(0,T)\) is dense in
\(L^2(0,T)\) and \(\mathcal E_T\hookrightarrow C([0,T];L^2(I))\), it suffices
to prove \eqref{eq:terminal-bound} for controls \(u\in C_c^\infty(0,T)\) in
this ball. In this and the next section, we write
\(\mathcal K=\partial_t+\mathcal L\).

\begin{lemma}\label{lem:lift}
Let \(y\) be a classical solution of \eqref{eq:pde} on \([0,T]\) with
\(0<T\le1\), and set \(\epsilon=\|y_0\|_2+\|u\|_{L^2(0,T)}\). Then the system
\begin{equation}\label{eq:pair}
 f_{xx}=-af,\qquad f_t=a_xf-(1+2a)f_x,\qquad a=y/6,\qquad
 (f,f_x)(T,0)=(1,0)
\end{equation}
admits a unique classical solution \(f\) on \([0,T]\times\overline I\).
Moreover, if \(\epsilon\) is sufficiently small depending only on \(L\), then
\(f>1/2\) on \([0,T]\times\overline I\) and
\begin{equation}\label{eq:lift-bounds}
 \sup_{0\le t\le T}\|f(t)-1\|_{H^2(I)}\le C_L\epsilon,
 \qquad \|f(T)-1\|_{H^2(I)}\le C_L\|y(T)\|_2.
\end{equation}
\end{lemma}

\begin{proof}
We solve the linear ODE system backwards from \((f,f_x)(T,0)=(1,0)\):
\[
 \frac{d}{dt}\begin{pmatrix}f\\ f_x\end{pmatrix}
 =\begin{pmatrix}a_x&-1\\ a_{xx}&-a_x\end{pmatrix}
 \begin{pmatrix}f\\ f_x\end{pmatrix}
 \qquad\text{at }x=0.
\]
This uniquely determines \(C^1\) Cauchy data at \(x=0\), and solving
\(f_{xx}=-af\) spatially for each \(t\in[0,T]\) defines a classical function
\(f\) on \([0,T]\times\overline I\). Set \(R=f_t+(1+2a)f_x-a_xf\).
Differentiating twice in \(x\) and using \(f_{xx}=-af\) gives
\[
 (\partial_x^2+a)R=-(a_t+a_x+a_{xxx}+6aa_x)f=0.
\]
Since \(a=f_{xx}=0\) at \(x=0\), the boundary ODE gives
\(R(t,0)=R_x(t,0)=0\), so spatial uniqueness forces \(R\equiv0\). Conversely,
any classical solution of \eqref{eq:pair} satisfies this boundary ODE, so \(f\)
is unique.

Testing \eqref{eq:pde} with \(2y\) gives
\(\frac{d}{dt}\|y(t)\|_2^2=u(t)^2-y_x(t,0)^2\), so
\(\sup_{0\le t\le T}\|y(t)\|_2\le\epsilon\). Put \(g=f-1\). Since
\(g_{xx}=-a(1+g)\) and \(H^2(I)\hookrightarrow L^\infty(I)\), interpolation on
\(I\) yields
\[
 \|g\|_{H^2(I)}\le C_L\bigl(\|g\|_2+\|g_{xx}\|_2\bigr)
 \le C_L\bigl(\|g\|_2+\epsilon(1+\|g\|_{H^2(I)})\bigr).
\]
For small \(\epsilon\), absorption gives
\(\|g\|_{H^2(I)}\le C_L(\|g\|_2+\epsilon)\). At \(t=T\), both Cauchy data of
\(g\) vanish at \(x=0\), so \(\|g(T)\|_{H^2(I)}\le C_L\|g_{xx}(T)\|_2\). Since
\(g_{xx}=-y(1+g)/6\) and \(\|y(T)\|_2\le\epsilon\), the same absorption gives
the terminal bound in \eqref{eq:lift-bounds}.

Differentiating \(f_{xx}=-af\) in \(x\) and adding the time equation gives
\(\mathcal Kg=-3ag_x\). Because \(g_{xx}=0\) at both endpoints, multiplying by
\(2g\) and integrating by parts yields
\[
 \frac{d}{dt}\|g\|_2^2=\jump{g_x^2-g^2}-6\int_I a g g_x\,dx.
\]
By the \(H^2\) bound and \(H^2(I)\hookrightarrow C^1(\overline I)\), the
right-hand side has magnitude at most \(C_L(\|g\|_2^2+\epsilon^2)\). Applying
Gronwall's inequality backwards on \([t,T]\) with \(T\le1\) gives
\(\sup_{0\le t\le T}\|g(t)\|_2\le C_L\epsilon\). With the \(H^2\)
bound, this yields \eqref{eq:lift-bounds} and, by Sobolev embedding, \(f>1/2\)
for small \(\epsilon\).
\end{proof}

\section{A single monotone moment for every rotating mode}
\label{sec:rotating}

\subsection{Choice of the weight}\label{sec:phase}

Let \(L\in\mathcal N\) satisfy \(\dim_{\R}\mathcal M_L\ge2\). By
Proposition~\ref{prop:dimension}, fix a pair \((k,\ell)\) with \(k>\ell\)
depending only on \(L\), and let \(\phi\) be the corresponding rotating mode
with frequency \(p>0\), phase \(\theta\in\{0,\pi/3,2\pi/3\}\), and
normalization \eqref{eq:mode-endpoints}. For \(T_0\in(0,1]\) satisfying
\(2pT_0\le\pi/6\) and \(t\in[0,T_0]\), write \(\tau=p(t+T_0)\) and set
\[
 \Theta(t,x)=p^{-1}\operatorname{Re}\bigl(ie^{-i\tau}\phi(x)\bigr),
 \qquad H=\Theta_{xx},\qquad \kappa(t)=p^{-1}\sin\tau.
\]
By \eqref{eq:mode-endpoints}, the endpoint values of \(pH\) are
\(\sin(\tau+\theta)\) at \(x=0\) and \(\sin(\tau-\theta)\) at \(x=L\), and
\(\int_I\Theta\,dx=2\kappa\sin\theta/p\). Since \(0<\tau\le\pi/6\), both
endpoint values of \(H\) equal \(\kappa\) when \(\theta=0\), whereas
\(\sin(\tau-\theta)<0<\sin\tau\le1/2\le\sin(\tau+\theta)\) when
\(\theta\in\{\pi/3,2\pi/3\}\). Thus, on \([0,T_0]\),
\begin{equation}\label{eq:weightsign}
 H(t,L)\le\kappa(t)\le H(t,0),\quad \int_I\Theta(t,x)\,dx\ge0,\quad
 \tfrac12\le\kappa'(t)\le1,\quad \tfrac12T_0\le\kappa(t)\le2T_0.
\end{equation}
All derivatives of \(\Theta\), \(H\), and \(\kappa\) on
\([0,T_0]\times\overline I\) are bounded independently of such \(T_0\). Since \(\mathcal K\Theta=\mathcal KH=0\)
and \(\Theta=\Theta_x=0\) at both endpoints, \((\Theta+H)_x=-\Theta_t\) and its
spatial derivative give
\begin{equation}\label{eq:weight-ends}
 H_x=0,\qquad H_{xx}=-H\qquad(x=0,L).
\end{equation}

\subsection{Proof of Theorem~\ref{thm:rotating}}\label{sec:moment}

For a classical solution \(y\) of \eqref{eq:pde} on \([0,T]\) with
\(0<T\le T_0\) and small \(\epsilon=\|y_0\|_2+\|u\|_{L^2(0,T)}\), let \(f>1/2\)
be the lift from Lemma~\ref{lem:lift} and set
\[
 h=f^{-2}-1,\quad b=\tfrac12(f-f^{-1})^2=\frac{h^2}{2(1+h)},
 \quad q=6(f_x/f)^2,\quad P(t,x)=\int_L^x h(t,r)\,dr.
\]
Since \(\mathcal Kf=-3af_x=3f_xf_{xx}/f\), the product rule gives
\(\mathcal K(f^{\pm2})=(qf^{\pm2})_x\), and hence
\begin{equation}\label{eq:reciprocal}
 \mathcal Kh=(q(1+h))_x,\qquad \mathcal Kb=(q(1+b))_x.
\end{equation}
At both endpoints \(f_{xx}=0\), so \(q(1+h)-h_{xx}=0\) and
\(q(1+b)-b_{xx}=2f_x^2\). Integrating the first law in \eqref{eq:reciprocal}
from \(L\) to \(x\) gives
\begin{equation}\label{eq:transport}
 \mathcal KP=h(t,L)+q(1+h).
\end{equation}
Consider the moment
\begin{equation}\label{eq:J-def}
 J(t)=\int_I\bigl(H(h-b)+(\kappa-H_xP)b\bigr)\,dx
      +\frac{\kappa}{L^2}\|xP\|_2^2.
\end{equation}

\begin{proof}[Proof of Theorem~\ref{thm:rotating}]
By Section~\ref{sec:lift}, it suffices to consider \(u\in C_c^\infty(0,T)\)
with \(0<T\le T_0\) and small \(\epsilon\). By \eqref{eq:lift-bounds},
\(\|h\|_{H^2(I)}\le C_L\epsilon\), \(b=(1/2+O_L(\epsilon))h^2\), and
\(|b_x|\le C_L\epsilon|h|\). By interpolation,
\begin{equation}\label{eq:smallflux}
 \|P\|_\infty\le\sqrt L\,\|h\|_2,\qquad
 \|q\|_1\le C_L\|h_x\|_2^2
 \le C_L\|h\|_2\|h\|_{H^2(I)}\le C_L\epsilon\|h\|_2.
\end{equation}

\smallskip\noindent\textbf{Step 1. Interior cancellation.}
For any smooth \(\Phi\), \(Z\), and \(F\) with \(\mathcal KZ=F_x\), integration
by parts gives
\[
 \frac{d}{dt}\int_I \Phi Z\,dx
 =\int_I\bigl((\mathcal K\Phi)Z-\Phi_xF\bigr)\,dx
  +\jump{\Phi(F-Z_{xx})+\Phi_xZ_x-(\Phi+\Phi_{xx})Z}.
\]
We test \(\mathcal K(h-b)=(q(h-b))_x\) with \(\Phi=H\), and
\(\mathcal Kb=(q(1+b))_x\) with \(\Phi=\kappa-H_xP\). Since
\(\mathcal KH=\mathcal KH_x=0\) and \(P_x=h\), we have
\((H_xP)_x=H_{xx}P+H_xh\) and, by \eqref{eq:transport},
\[
 \mathcal K(H_xP)=H_x\bigl(h(t,L)+q(1+h)\bigr)+3(H_{xx}h)_x.
\]
The three interior terms proportional to \(qH_x\) cancel identically:
\[
 -(h-b)+h(1+b)-b(1+h)=0.
\]
The full interior contribution is therefore
\[
 \kappa'\int_I b\,dx
 +\int_I\bigl(PH_{xx}q(1+b)-(H_xh(t,L)+3(H_{xx}h)_x)b\bigr)\,dx,
\]
where the second integral is \(O_L(\epsilon\|h\|_2^2)\) by \eqref{eq:smallflux}
and \(\|h\|_\infty+\|h_x\|_\infty\le C_L\epsilon\).

By \eqref{eq:weight-ends} and the endpoint formulas for \(h_{xx}\) and
\(b_{xx}\), the boundary terms sum to
\[
 \jump{2(\kappa-H)f_x^2-\kappa b+(H_xP)_{xx}b-(H_xP)_x b_x}.
\]
Here \(\jump{2(\kappa-H)f_x^2}\ge0\) by \eqref{eq:weightsign}. At both
endpoints, \eqref{eq:weight-ends} gives \((H_xP)_x=-HP\) and
\(|(H_xP)_{xx}|\le C_L\epsilon\). Using \(|b_x|\le C_L\epsilon|h|\),
\eqref{eq:smallflux}, and Young's inequality gives
\begin{equation}\label{eq:bulk}
\begin{aligned}
 \frac{d}{dt}\int_I\bigl(H(h-b)+(\kappa-H_xP)b\bigr)\,dx
 &\ge\kappa'\int_I b\,dx-\kappa\jump{b}\\
 &\quad-C_L\epsilon\bigl(\|h\|_2^2+h(t,0)^2+h(t,L)^2\bigr).
\end{aligned}
\end{equation}

\smallskip\noindent\textbf{Step 2. Recovery of the right boundary term.}
Since \(xP\) vanishes at both endpoints and
\(\mathcal K(xP)=x\mathcal KP+P+3h_x\), integration by parts with \(P_x=h\)
yields
\[
\begin{aligned}
 \frac{d}{dt}\|xP\|_2^2
 &=\jump{(P+xh)^2}+2\int_I xP\,(x\mathcal KP+P+3h_x)\,dx\\
 &=L^2h(t,L)^2+2P(t,0)^2
   +2\int_I x\bigl(xP\mathcal KP+P^2-3h^2\bigr)\,dx.
\end{aligned}
\]
By \eqref{eq:transport} and \eqref{eq:smallflux},
\[
 \left|\int_I x^2P\mathcal KP\,dx\right|
 \le C_L\|h\|_2\bigl(|h(t,L)|+\epsilon\|h\|_2\bigr).
\]
Since \(\kappa'\ge0\) and \(2P(t,0)^2\ge0\), Young's inequality gives
\[
 \frac{d}{dt}\left(\frac{\kappa}{L^2}\|xP\|_2^2\right)
 \ge\tfrac34\kappa h(t,L)^2-C_L\kappa\|h\|_2^2.
\]
This absorbs \(-\kappa b(t,L)\) in \eqref{eq:bulk}, since
\(b=(1/2+O_L(\epsilon))h^2\) and \eqref{eq:weightsign} holds. We first fix
\(T_0\) small depending only on \(L\) so that \(C_L\kappa\le1/16\), and then
take \(\epsilon\) small relative to \(T_0\). This yields
\[
 J'(t)\ge\tfrac18\|h\|_2^2+\tfrac18\kappa\bigl(h(t,0)^2+h(t,L)^2\bigr)\ge0.
\]

\smallskip\noindent\textbf{Step 3. Endpoint comparison.}
Set \(g=f-1\). Direct expansion gives
\[
 h-b=\tfrac12(f^{-2}-f^2)
 =-2g+g^2-\frac{g^3(3g+4)}{2(1+g)^2}
 =-2g+g^2+O_L(\epsilon b),
\]
since \(b=g^2(g+2)^2/(2(1+g)^2)\) and \(\|g\|_\infty\le C_L\epsilon\).
Because \(\kappa-H_xP\ge T_0/4\) for small \(\epsilon\), the term
\((\kappa-H_xP)b\) absorbs the remainder from \(H(h-b)\) in \eqref{eq:J-def},
while \(\frac{\kappa}{L^2}\|xP\|_2^2\ge0\). Integrating twice by parts with
\(H=\Theta_{xx}\) and using \(g_{xx}=-y(1+g)/6\) gives
\[
 J(t)\ge\int_I H(-2g+g^2)\,dx
 =\int_I\Theta\bigl(\tfrac13(1-g^2)y+2g_x^2\bigr)\,dx.
\]
Since \(\int_I\Theta\,dx\ge0\) by \eqref{eq:weightsign}, subtracting
\(\min_{\overline I}g_x(t,\cdot)^2\) from \(g_x^2\) can only decrease the
integral. The oscillation of \(g_x^2\) is bounded by
\(2\int_I|g_xg_{xx}|\,dx\le2\|g_x\|_2\|g_{xx}\|_2\le C_L\epsilon\|y(t)\|_2\),
whence
\[
 J(t)\ge\tfrac13\int_I\Theta(t,x)y(t,x)\,dx-C_L\epsilon\|y(t)\|_2.
\]
Since \(\Theta_{xx}(0,0)=H(0,0)\ge\kappa(0)>0\), we may fix a real
\(\psi\in C_c^\infty(I)\) with \(\int_I\Theta(0,x)\psi(x)\,dx=1\). For
\(y(0)=\rho\psi\) with \(\rho>0\), this bound gives \(J(0)\ge\rho/4\) for small
\(\epsilon\). At \(t=T\), \eqref{eq:lift-bounds} gives
\(\|h(T)\|_\infty\le C_L\|y(T)\|_2\), so \eqref{eq:J-def} yields
\(J(T)\le C_1\|y(T)\|_2\) for a constant \(C_1>0\) depending only on \(L\).
Since \(J'\ge0\), we obtain
\[
 \rho/4\le J(0)\le J(T)\le C_1\|y(T)\|_2.
\]
With \(T_0\) and \(\psi\) fixed, we choose \(\eta,\rho_0>0\) so that
\(\eta+\rho_0\|\psi\|_2\) lies in the smallness range above and in
Section~\ref{sec:lift}. Smooth approximation as in Section~\ref{sec:lift}
establishes \eqref{eq:terminal-bound} with \(c=1/(4C_1)\).
\end{proof}

\paragraph*{Formalization.}
A self-contained Lean~4 formalization of the main results together with the
checks in Section~\ref{sec:cc-check} is archived at\\
\url{https://github.com/liuzhaobo-site/kdv-all-critical-lean/releases/tag/v1.0.1}.

\paragraph*{Acknowledgments.}
The authors used OpenAI's ChatGPT and Codex to assist with literature search,
proof exploration, and manuscript editing. All mathematical arguments and the
final text were independently verified by the authors, who take full
responsibility for all content.

{\small\raggedright

}

\bigskip
{\small\noindent
\textsc{Yuesheng Zhuo}\\
Institute for Advanced Study, Shenzhen University, Shenzhen, China\\
\emph{Email:} \href{mailto:yorzenn@gmail.com}{\texttt{yorzenn@gmail.com}}

\medskip\noindent
\textsc{Zhaobo Liu} (corresponding author)\\
Institute for Advanced Study, Shenzhen University, Shenzhen, China\\
\emph{Email:} \href{mailto:liuzhaobo@szu.edu.cn}{\texttt{liuzhaobo@szu.edu.cn}}
}
\end{document}